\documentclass[a4paper]{amsart}
\usepackage{graphicx} 
\usepackage{amsthm,amssymb}

\usepackage{hyperref}
\hypersetup{
    colorlinks=true,
    linkcolor=blue,
    filecolor=magenta,
    urlcolor=cyan,
    citecolor=magenta
}

\DeclareMathOperator{\IC}{\mathbb{C}}
\DeclareMathOperator{\IQbar}{\overline{\mathbb{Q}}}
\DeclareMathOperator{\IZ}{\mathbb{Z}}
\DeclareMathOperator{\IH}{\mathbb{H}}

\newcommand{\id}{\mathrm{id}}
\newcommand{\pr}{\mathrm{pr}}
\newcommand{\Unl}{\mathrm{Unl}}
\newcommand{\ws}{\mathrm{ws}}

\newtheorem{thm}{Theorem}[section]

\newtheorem{conj}[thm]{Conjecture}

\newtheorem{cor}[thm]{Corollary}

\title{Generic Zilber--Pink for Shimura varieties}
\author[V.~Aslanyan]{Vahagn Aslanyan}
\address[V.~Aslanyan]{Department of Mathematics, University of Manchester, Manchester, UK}
\email{vahagn.aslanyan@manchester.ac.uk}
\author[G.~A.~Dill]{Gabriel A. Dill}
\address[G.~A.~Dill]{Institut de Math\'ematiques, Universit\'e de Neuch\^atel, Rue Emile-Argand 11, 2000 Neuch\^atel, Switzerland}
\email{gabriel.dill@unine.ch}
\author[S.~Eterovi\'c]{Sebastian Eterovi\'c}
\address[S.~Eterovi\'c]{Kurt G\"odel Research Center, Universit\"at Wien, 1090 Wien, Austria}
\email{sebastian.eterovic@univie.ac.at}
\author[G.~Fowler]{Guy Fowler}
\address[G.~Fowler]{Department of Mathematics, University of Manchester, Manchester, UK\newline
	\indent Heilbronn Institute for Mathematical Research, Bristol, UK}
\email{guy.fowler@manchester.ac.uk}
\date{\today}


\begin{document}

\begin{abstract}

    We prove that the Zilber--Pink conjecture for a subvariety $V$ of a Shimura variety $S$ reduces to the Zilber--Pink conjecture for those projections of $V$ to products of simple factors of $S$ that are defined over $\IQbar$.
\end{abstract}

\maketitle

\section{Introduction}

The Zilber--Pink conjecture is the central conjecture concerning unlikely intersections in arithmetic geometry.
It emerged, independently and in different contexts, in the work of Zilber \cite{Zilber02}, Bombieri, Masser, and Zannier \cite{BombieriMasserZannier99}, and Pink \cite{Pink05}.
We refer the reader to \cite{Pila22, Daw26} for recent surveys on the Zilber--Pink conjecture and unlikely intersections in general.

In this paper, we consider the Zilber--Pink conjecture for (pure) Shimura varieties.
Fix $S$ to be a Shimura variety of the form $S = S_1 \times \cdots \times S_\ell$, where $S_1, \ldots, S_\ell$ are Shimura varieties with simple adjoint groups. 
(Note that every pure Shimura variety is, up to taking a finite quotient, of this form.)
Given a subset $I \subseteq \{1,\hdots,\ell\}$, we write $\pr_I$ for the projection from $S$ onto $\prod_{i \in I}{S_i}$ (with the empty product defined to be the trivial Shimura variety).
All Shimura varieties in this article are considered as varieties over $\IQbar$.
We adopt throughout the conventions that all varieties are irreducible and all subvarieties are closed.
We denote by $\overline{V}$ the Zariski closure of a set $V$. If $K \subseteq L$ is an extension of algebraically closed fields and $V$ is a variety over $K$, then we denote the base change of $V$ to $L$ by $V_L$.

Given a subvariety $V \subseteq S$, denote by $\Unl(V)$ the \textit{unlikely locus} of $V$, i.e.~the intersection of $V$ with the union of all the special subvarieties of $S$ of codimension $> \dim V$.
Pink's formulation of the Zilber--Pink conjecture for $S$ is the following statement.

\begin{conj}[Zilber--Pink for Shimura varieties]
    Let $V \subseteq S$ be a subvariety not contained in a proper special subvariety of $S$.
    Then $\overline{\Unl(V)} \neq V$.
\end{conj}

Other formulations of the Zilber--Pink conjecture are stated in terms of atypical or optimal subvarieties of $V$; see \cite[\S12]{BarroeroDill25} for a proof of the equivalence of the different formulations of the conjecture.
Our main result is the following case of this conjecture.

\begin{thm}\label{thm:main}
    Let $V \subseteq S_{\IC}$ be a subvariety not contained in a proper special subvariety of $S$.
Suppose that, for every subset $I \subseteq \{1,\hdots,\ell\}$, either the Zariski closure $V_I$ of $\pr_I(V)$ is not the base change of a subvariety defined over $\IQbar$ or $\overline{\Unl(V_I)} \neq V_I$. 
Then $\overline{\Unl(V)} \neq V$.
\end{thm}

\subsection{Related results}

The special case of Theorem~\ref{thm:main} where $\ell = 1$, i.e.~when $S$ itself is a Shimura variety with simple adjoint group, was proved by Barroero and the second author \cite[Theorem~A.2]{BarroeroDill26}.
For $\ell \geq 1$, a result related to Theorem~\ref{thm:main} was obtained by Klingler and Tayou \cite[Corollary~1.7]{KlinglerTayou25}.
For a subvariety $V \subseteq S$ not contained in a proper special subvariety of $S = S_1 \times \ldots \times S_\ell$, Klingler and Tayou proved (in the notation of Theorem~\ref{thm:main}) that if, for every $i \in \{1, \ldots, \ell\}$, the subvariety $V_{\{i\}}$ is either constant or not defined over $\IQbar$, then $\overline{\Unl(V)} \neq V$.

Stronger results than these are known in the case where $S$ is a power of the modular curve $Y(1) = \mathrm{SL}(2, \IZ) \backslash \IH$.
Note that for a subvariety $V \subset Y(1)^n$, every projection of $V$ to $Y(1)$ is either dominant or constant, so the result of Klingler and Tayou \cite[Corollary~1.7]{KlinglerTayou25} applies in this setting only when $V$ is a point (in which case the Zilber--Pink conjecture is trivial).
The first, third, and fourth authors \cite[Theorem~1.1]{AslanyanEterovicFowler26} proved that if $V \subseteq Y(1)^n$ is a subvariety of dimension $d$ not contained in a proper special subvariety and such that $V_I$ is not defined over $\IQbar$ for every $I \subseteq \{1, \ldots, n\}$ with $|I| = d+2$, then $\overline{\Unl(V)} \neq V$.
Pila \cite[Theorem~7.6]{Pila17} had earlier proved the $d=1$ case of this result via a different method.

All of the results \cite[Theorem~A.2]{BarroeroDill26},  \cite[Corollary~1.7]{KlinglerTayou25}, and \cite[Theorem~1.1]{AslanyanEterovicFowler26} may be obtained as consequences of Theorem~\ref{thm:main}, as we show in Section~\ref{sec:consequences}.
Notably, Theorem~\ref{thm:main} also strengthens these prior results by allowing some of the positive-dimensional subvarieties $V_I$ to be defined over $\IQbar$, provided that the conclusion of the Zilber--Pink conjecture (i.e.~$\overline{\Unl(V_I)} \neq V_I$) is known already for these $V_I$.
In particular, our result gives a way to use known cases of the Zilber--Pink conjecture for subvarieties defined over $\IQbar$ to obtain new cases of the Zilber--Pink conjecture for subvarieties not defined over $\IQbar$.

For example, the proof of the Zilber--Pink conjecture for curves in $Y(1)^3$ defined over $\IQbar$ was recently completed by Papas \cite{Papas26}.
In light of this result, Theorem~\ref{thm:main} implies that $\overline{\Unl(V)} \neq V$ for every curve $V \subset Y(1)^4$ not defined over $\IQbar$ and not contained in a proper special subvariety.
In other words, the Zilber--Pink conjecture holds for every curve $V \subseteq Y(1)^4$ not defined over $\IQbar$.
Note that the Zilber--Pink conjecture for curves in $Y(1)^n$ reduces to the case of curves in $Y(1)^4$.
Therefore, as a consequence of Theorem~\ref{thm:main}, the only remaining open case of the Zilber--Pink conjecture for curves in $Y(1)^n$ is the case of curves $V \subset Y(1)^4$ defined over $\IQbar$ and not covered by other known results in this setting (e.g.~\cite{HabeggerPila12, DawOrr25, Papas24}).

Barroero and the second author have shown \cite[Theorem~10.7]{BarroeroDill25} that the Zilber--Pink conjecture for Shimura varieties over $\IQbar$ implies the conjecture over $\IC$. However, this reduction is done for the formulation of the conjecture in terms of optimal subvarieties and it involves passing from the original Shimura variety to a rather large class of Shimura varieties, obtained by iteratively taking quotients of Shimura subvarieties. In the present article, using similar techniques, we consider Pink's formulation instead and we reduce the conjecture for a subvariety of a product to all projections to subproducts that are defined over $\IQbar$. 

We expect that our method of proof of Theorem~\ref{thm:main} should extend to the case of mixed Shimura varieties and, more generally, possibly also variations of Hodge structures.
Our proof relies in part on the Ax--Schanuel theorem for Shimura varieties \cite{MokPilaTsimerman19};
corresponding Ax--Schanuel theorems are also known for these more general settings \cite{Chiu25, GaoKlingler24}. 
In light of recent developments around the Zilber--Pink conjecture, we have decided to make the initial version of our result available now.

\subsection{Acknowledgments}
Part of this work was done during the workshop ``Unlikely intersections and the model theory of transcendental functions'' held at the University of Manchester in September 2026.
The authors would like to thank the other participants in the workshop, particularly Vincenzo Mantova and David Smith, for helpful discussions related to this project.

V.A. was supported by EPSRC Open Fellowship EP/X009823/1. S.E.~was supported by the Austrian Science Fund (FWF) 10.55776/ESP1584024.

For the purpose of open access, the authors have applied a Creative Commons Attribution (CC BY) licence to any Author Accepted Manuscript version arising from this submission.

\subsection{AI statement}
No AI tools were used in this work, but we heartily thank Claude\footnote{\url{https://x.com/__alpoge__/status/2130080183470411888}.} and OpenAI \cite{OAI:Effective-Zilber-Pink-for-mixed-Shimura-varieties-December-11-2026} for inspiring us to accelerate the process of writing it up.

\section{Proof of Theorem~\ref{thm:main}}

\subsection{Some conventions}

Recall that all varieties are irreducible, all subvarieties are closed, and all Shimura varieties are considered as varieties over $\IQbar$. 
We now introduce some standard terminology from the literature on unlikely intersections problems.

For a subvariety $W \subseteq S_{\IC}$, where $S$ is a Shimura variety, we write $\langle W \rangle$ for the \textit{special closure} of $W$ (i.e.~the smallest special subvariety of $S$ containing $W$) and $\langle W \rangle_{\ws}$ for the \textit{weakly special closure} of $W$ (i.e.~the smallest weakly special subvariety of $S$ containing $W$).
These concepts are well-defined, because irreducible components of an intersection of (weakly) special subvarieties are (weakly) special, see \cite[Lemma~6.8]{BarroeroDill25}. 
We also write $\delta(W) = \dim \langle W \rangle - \dim W$ for the \textit{defect} of $W$ and $\delta_{\ws}(W) = \dim \langle W \rangle_{\ws} - \dim W$ for the \textit{weak defect} of $W$.
Recall that $\Unl(W)$ denotes the \textit{unlikely locus} of $W$, i.e.~intersection of $W$ with the union of all special subvarieties of $S$ of codimension $> \dim W$.

Given some subvariety $V \subseteq S_{\IC}$, a subvariety $W \subseteq V$ is called \textit{optimal} (respectively, \textit{weakly optimal}) for $V$ in $S$ if $W$ is maximal for its defect (respectively, for its weak defect) among subvarieties of $V$. Usually $V$ and $S$ will be clear from context and we will refer simply to optimal (respectively, weakly optimal) subvarieties.

\subsection{Proof of Theorem~\ref{thm:main}}

Recall that $S = S_1 \times \cdots \times S_\ell$ is a product of Shimura varieties with simple adjoint groups. Given a subset $I \subseteq \{1,\hdots,\ell\}$, we write $\pr_I$ for the projection from $S$ onto $\prod_{i \in I}{S_i}$ (with the empty product defined to be the trivial Shimura variety).

\begin{proof}
Let $V \subseteq S_{\IC}$ be a subvariety such that $\langle V \rangle = S$.
There exists a subfield $L \subseteq \IC$ of finite transcendence degree over $\IQbar$ such that $V$ is the base change of a subvariety of $S_L$.

We want to show by induction on the transcendence degree of $L$ over $\IQbar$ that the statement of the theorem holds for $S$ and that the analogous statement also holds for any subproduct $\prod_{i \in I}{S_i}$ of $S$. The base case ($L = \IQbar$) is trivial (take $I = \{1,\hdots,\ell\}$).

For the inductive step, suppose that $V \subseteq S_L$ is a subvariety such that $\langle V \rangle = S_L$. (We do the proof for $S$, but it works in the same way for any subproduct $\prod_{i \in I}{S_i}$ of $S$.)

We choose some algebraically closed subfield $K \subseteq L$ such that $L$ has transcendence degree $1$ over $K$. There exists a subvariety $V_0 \subseteq S_K$ such that $V \subseteq (V_0)_L$, minimal among subvarieties of $S_K$ with this property, and $\dim V_0 \in \{\dim V, \dim V + 1\}$. If $\dim V_0 = \dim V$, then $V$ is the base change of a subvariety of $S_K$ and we are done by induction, so we assume from now on that $\dim V_0 = \dim V + 1$.

Let $W$ be an irreducible component of an intersection between $V$ and some special subvariety of $S_{\IC}$ of codimension $> \dim V$. Again, there exists a subvariety $W_0 \subseteq S_K$ such that $W \subseteq (W_0)_L$, minimal among subvarieties of $S_K$ with this property, and $\dim W_0 \in \{\dim W, \dim W + 1\}$. If $\dim W_0 = \dim W$, then $W$ is contained in the Zariski closure of $V \cap S(K)$, which is a proper Zariski closed subset of $V$, and so we are done in this case. So, from now on, we assume that $\dim W_0 = \dim W + 1$.

We can find a subvariety $W' \subsetneq V_0$ such that $W_0 \subseteq W'$, $\delta(W') \leq \delta(W_0)$, and $W'$ is optimal for $V_0$ in $S_K$. Since $\delta(W_0) < \dim S - \dim V - 1 = \delta(V_0)$, we must have $W' \neq V_0$.
It follows that $W'$ is also weakly optimal for $V_0$ in $
S_K$ and so (see \cite[Proposition 6.3]{daw-ren} or \cite[Theorem~9.6]{BarroeroDill25} for example)
\[ \langle W' \rangle_{\ws} = \phi(\psi^{-1}(w)),\]
where the pair of $\phi: S' \to S$ and $\psi: S' \to T$ comes from a finite set of Shimura morphisms that depends only on $V_0$, but not on $W$ or $W_0$, and $w \in T(K)$. 
Note this fact relies on the Ax--Schanuel theorem for Shimura varieties \cite{MokPilaTsimerman19}.
In our setting, we can choose this finite set of Shimura morphisms such that for each of its elements $(\phi,\psi)$, either $\phi(S') \neq S$ or $\phi = \id_{S}$ and $\psi = \pr_I$ for some subset $I \subseteq \{1,\hdots,\ell\}$.

If $\phi(S') \neq S$, then $V \cap \phi(S')_L \subsetneq V$, since $\phi(S')_L$ is special and $\langle V \rangle = S_L$. It therefore follows that $W'$, and hence $W$ also, is contained in a proper Zariski closed subset of $V$ and we are done.

Otherwise, we know that $W'$ is contained in a fiber of $\psi = \pr_I$ for some $I \subsetneq \{1,\hdots,\ell\}$. By weak optimality, $W'$ is actually equal to an irreducible component of a fiber of $\psi|_{V_0}$. Set $V_{0,I} = \overline{\pr_I(V_0)}$. We know from the Fiber Dimension Theorem that $\dim W' \geq \dim V_0 - \dim V_{0,I}$. If $\dim W' > \dim V_0 - \dim V_{0,I}$, then it follows from the Fiber Dimension Theorem that $W'$ is contained in a proper Zariski closed subset $Z$ of $V_0$. But by the minimality of $V_0$, we must have $Z_L \cap V \subsetneq V$ and so $W$ is contained in a proper Zariski closed subset of $V$ and we are done.

Hence, from now on, we may and do assume that $\dim W' = \dim V_0 - \dim V_{0,I}$. We have $\psi(W') = \psi(W_0) = \psi(W) = \{w\}$ for some $w \in \pr_I(V_0)(K)$. Since $\langle W' \rangle$ contains $\langle W' \rangle_{\ws}$, which is equal to $\pr_I^{-1}(w)$, we can conclude that
\begin{align*}
\delta(\{w\}) &= \delta(W') - \dim \pr_I^{-1}(w) + \dim V_0 - \dim V_{0,I}\\
&< \dim S - \dim V - 1 - \dim \pr_I^{-1}(w) + \dim V_0 - \dim V_{0,I}\\
&= \dim \left(\prod_{i \in I}{S_I}\right) - \dim V_{0,I}.
\end{align*}
Therefore, $\{w\} \subseteq \Unl(V_{0,I})$.

Set $V_I = \overline{\pr_I(V)}$. If $V_I$ is not defined over $K$, then it follows that $W$ is contained in the Zariski closure of $\pr_I^{-1}(\prod_{i \in I}{S_i(K)}) \cap V$, which is a proper Zariski closed subset of $V$, and we are done. Otherwise, it follows from the minimality of $V_0$ that $V_I = V_{0,I}$, and we know already by induction that $\overline{\Unl(V_I))} \subsetneq V_I$. This completes the proof.
\end{proof}

\section{Some Consequences}\label{sec:consequences}

In this section, we will show how to deduce the previous generic Zilber--Pink results mentioned in the introduction, viz.~\cite[Theorem~A.2]{BarroeroDill26}, \cite[Corollary~1.7]{KlinglerTayou25}, and \cite[Theorem~1.1]{AslanyanEterovicFowler26}, from Theorem~\ref{thm:main}. The first two of these are encompassed by the following result.

\begin{cor}
Let $S = S_1 \times \cdots \times S_\ell$ be a product of Shimura varieties with simple adjoint groups.
    Let $V \subseteq S_{\IC}$ be a subvariety not contained in a proper special subvariety of $S$.
    Moreover, suppose that, for every  $i \in \{1,\hdots,\ell\}$, the Zariski closure $V_{\{i\}}$ of $\pr_{\{i\}}(V)$ is not the base change of a subvariety defined over $\IQbar$. 
    Then $\overline{\Unl(V)} \neq V$.
\end{cor}

\begin{proof}
    This follows immediately from Theorem~\ref{thm:main}.
\end{proof}

\begin{cor}
    Let $V \subseteq Y(1)^n$ be a subvariety of dimension $d$ that is not contained in a proper special subvariety of $Y(1)^n$.
    Suppose, for every $I \subseteq \{1, \ldots, n\}$ with $|I| = d+2$, that the Zariski closure $V_I$ of $\pr_I(V)$ is not the base change of a subvariety defined over $\IQbar$. 
    Then $\overline{\Unl(V)} \neq V$.
\end{cor}

\begin{proof}
    We first prove that the hypothesis of the corollary holds not only for $V$, but also for the Zariski closure $V_J$ of $\pr_J(V)$ for an arbitrary $J \subset \{1, \ldots, n\}$. By induction, it is enough to consider the case where $J = J_i = \{1,\hdots,n\} \backslash \{i\}$ for some $i \in \{1,\hdots,n\}$. In this case, there are two possibilities: either $\dim V_J = \dim V$ and the hypothesis trivially holds for $V_J$ or $V = \pr_J^{-1}(V_J)$ and $\dim V_J = d - 1$. In the second case, let $I \subseteq J$ be an arbitrary subset such that $|I| = \dim V_J + 2 = d + 1$. Then, the hypothesis for $V$ implies that $V_{I \cup \{i\}} = \pr_I^{-1}(V_I)$ is not defined over $\IQbar$, and therefore $V_I = (V_J)_I$ cannot be defined over $\IQbar$ either.

    Next, thanks to Pila's proof of the Andr\'e-Oort conjecture for powers of $Y(1)$ \cite[Theorem 1.1]{Pila11}, we know that $\overline{\Unl(V')} \neq V'$ for every subvariety $V' \subset Y(1)^{n'}$ such that $\dim V' \geq n'-1$. Thus, it follows from Theorem \ref{thm:main} that it is enough to show that, for every $I \subset \{1, \ldots, n\}$, either $\dim V_I \geq |I| - 1$ or $V_I$ is not defined over $\IQbar$. But by the previous paragraph, we know that also $V_I$ satisfies the hypothesis of the corollary, which in particular implies that $V_I$ cannot be defined over $\IQbar$ if $\dim V_I \leq |I| - 2$.
\end{proof}

\bibliographystyle{alphaurl}
\bibliography{refs}{}

\end{document}